\DocumentMetadata{lang=en-US,tagging=on,pdfversion=1.7}
\documentclass[11pt,letterpaper]{article}
\usepackage[T1]{fontenc}
\usepackage{amsmath,amsthm,mathtools}
\usepackage{newtxtext,newtxmath,microtype}
\usepackage[margin=1in,headheight=15pt,headsep=14pt,footskip=30pt]{geometry}
\usepackage{xcolor,fancyhdr}
\usepackage{booktabs,tabularx}
\usepackage{tikz}
\ExplSyntaxOn
\bool_if_exist:NT \g__tag_float_sect_bool
  { \bool_gset_false:N \g__tag_float_sect_bool }
\cs_if_exist:cT { __socket_tagsupport/tikz/picture/end_plug_alt:w }
  {
    \tl_set_eq:Nc \l_tmpa_tl { __socket_tagsupport/tikz/picture/end_plug_alt:w }
    \regex_replace_once:nnNT {2\+\c{pgf@picmaxx}} {2+\c{pgf@picmaxy}} \l_tmpa_tl
      { \cs_set_eq:cN { __socket_tagsupport/tikz/picture/end_plug_alt:w } \l_tmpa_tl }
  }
\ExplSyntaxOff
\tagpdfsetup{role/new-attribute={enumerate}{/O /List /ListNumbering /Decimal}}
\makeatletter
\let\c@figure\c@table
\makeatother
\definecolor{linkblue}{RGB}{0,85,170}
\usepackage[unicode,colorlinks=true,linkcolor=linkblue,citecolor=linkblue,urlcolor=linkblue]{hyperref}
\usepackage{bookmark}
\usepackage{hypcap}
\makeatletter
\newcommand{\proofstep}[1]{\paragraph{#1.}\leavevmode\bookmark[level=2,dest=\@currentHref]{#1}}
\makeatother
\newtheorem{theorem}{Theorem}
\newtheorem{lemma}[theorem]{Lemma}
\theoremstyle{remark}
\newtheorem*{remark}{Remark}
\theoremstyle{plain}
\newcommand{\R}{\mathbb R}
\newcommand{\C}{\mathbb C}
\newcommand{\im}{\operatorname{Im}}
\newcommand{\re}{\operatorname{Re}}
\newcommand{\arxiv}[1]{\href{https://arxiv.org/abs/#1}{arXiv\kern.06em #1}}
\newcommand{\doi}[1]{\href{https://doi.org/#1}{doi\kern.1em #1}}
\newcommand{\shortname}{Riemann zeta zeros as 1-d Dirac eigenvalues}
\newcommand{\D}{\mathcal D}
\newcommand{\V}{\mathcal V}
\newcommand{\PT}{\mathcal{PT}}
\hypersetup{pdftitle={Riemann zeta zeros as 1-d Dirac eigenvalues},
 pdfauthor={Richard S. Laugesen},
 pdfsubject={Dirac and scalar first order operators for the zeros of the Riemann zeta function},
 pdfkeywords={Dirac operator, scalar first order operator, integral condition, Jordan chains, Riemann zeta function, CC BY 4.0}}
\title{\shortname}
\author{Richard S. Laugesen}
\makeatletter
\renewcommand{\@maketitle}{%
  \begingroup\centering
  {\LARGE\bfseries\@title\par}
  \medskip
  {\large\@author\par}
  \endgroup}
\makeatother
\begin{document}
\maketitle
\begingroup
\renewcommand{\thefootnote}{}
\footnotetext[0]{\emph{MSC 2020.} Primary 34L40, 11M26. Secondary 34L10.\par
\noindent For a fuller account of this work, see \emph{Zeta zeros as 1-d Dirac eigenvalues} (\href{https://hexagonmath.org/2612.01600v2}{Hexagon 2612.01600v2}). There we extend both constructions to Dedekind zeta functions, interpret the de Bruijn--Newman transition through a perturbation of the Dirac operator and examine how primes enter the resolvent trace and the zero count.\par
\noindent 20~December~2026.}
\endgroup

\begin{abstract}
We construct a nonselfadjoint Dirac operator on the line whose eigenvalues are exactly the zeros of Riemann's $\xi(\tfrac12+iz)$, with algebraic multiplicities equal to the orders of the zeros. The operator has analytic coefficients and compact resolvent. Its generalized eigenfunctions are complete in $L^2(\R;\C^2)$. We further obtain the same spectrum with the same multiplicities from a scalar first order differential operator whose domain is restricted to functions of integral zero. Neither construction relies on the Riemann hypothesis.
\end{abstract}
\vspace{-0.45\baselineskip}
\setlength{\abovedisplayskip}{7pt plus 2pt minus 5pt}
\setlength{\belowdisplayskip}{7pt plus 2pt minus 5pt}
\section{Introduction and main result}

Do we really need two differential equations to obtain the Riemann zeta zeros as eigenvalues? We first use Riemann's Fourier formula to construct a Dirac operator on the line whose eigenvalues correspond precisely to the nontrivial zeros, with multiplicities preserved. We then show that a single first order equation suffices, provided we require functions in the domain of the scalar operator to have integral zero.

Write $\xi(s)=\tfrac12s(s-1)\pi^{-s/2}\Gamma(s/2)\zeta(s)$, so that the zeros of \(\xi\) are precisely the nontrivial zeros of \(\zeta\), with multiplicities preserved. Translating and rotating, we consider the entire function $\Xi(z)=\xi(\tfrac12+iz)$. Riemann's Fourier formula (see Csordas \cite[(1.1)--(1.2)]{Cs}) represents it as 
\begin{equation}\label{Fourier}
 \Xi(z)=\int_\R F(x)e^{2izx}\,dx 
\end{equation}
where the kernel is 
\begin{equation}\label{kernel}
 F(x)=4\sum_{m=1}^{\infty}
 \big(2\pi^2m^4e^{9x}-3\pi m^2 e^{5x}\big)e^{-\pi m^2e^{4x}}. 
\end{equation}
Section~\ref{ends} proves formula \eqref{Fourier} and recalls the positivity and evenness of $F$.

\begin{figure}[htbp]
\centering
\begin{tikzpicture}[
  alt={Both plots span x from minus one half to one half. On the left, the kernel F
       forms a symmetric bell, peaking near 1.79 at zero and falling almost to
       zero at both ends. On the right, q rises from about minus 42 through the
       origin to 42, steepening toward both ends.},
  x=184pt,font=\small,
  guide/.style={draw=black!22,line width=.3pt},
  axis/.style={draw=black!68,line width=.55pt},
  graph/.style={draw=linkblue,line width=1.25pt,line join=round,line cap=round}]
\newcommand{\xticksat}[1]{%
  \foreach \t in {-0.5,-0.25,0,0.25,0.5}
    \draw[axis] (\t,#1) -- ++(0,-3pt) node[below,text=black,inner sep=2pt] {$\t$};
  \node[anchor=base,yshift=-11.5pt] at (0.59,#1) {$x$};}
\begin{scope}[y=48pt]
  \foreach \t in {0,0.5,1,1.5,2}
    \draw[guide] (-.5,\t) node[left,text=black,inner sep=4pt] {$\t$} -- (.5,\t);
  \draw[guide] (0,0) -- (0,2);
  \draw[axis] (-.5,2) -- (-.5,0) -- (.5,0);
  \xticksat{0}
  \node[font=\normalsize] at (-.36,1.71) {$F(x)$};
  \foreach \s in {-1,1}{
    \draw[graph,xscale=\s] (0,1.7867876)
      .. controls (0.01041667,1.7867876) and (0.02083333,1.76466722) .. (0.03125,1.72245842)
      .. controls (0.04166667,1.68024963) and (0.05208333,1.61801738) .. (0.0625,1.54136511)
      .. controls (0.07291667,1.46471285) and (0.08333333,1.37375804) .. (0.09375,1.27628741)
      .. controls (0.10416667,1.17881679) and (0.11458333,1.07497014) .. (0.125,0.97274964)
      .. controls (0.13541667,0.87052914) and (0.14583333,0.77005123) .. (0.15625,0.67756455)
      .. controls (0.16666667,0.58507786) and (0.17708333,0.50063268) .. (0.1875,0.42744162)
      .. controls (0.19791667,0.35425056) and (0.20833333,0.29228269) .. (0.21875,0.24157431)
      .. controls (0.22916667,0.19086593) and (0.23958333,0.15132933) .. (0.25,0.1207549)
      .. controls (0.26041667,0.09018048) and (0.27083333,0.06847315) .. (0.28125,0.05259859)
      .. controls (0.29166667,0.03672403) and (0.30208333,0.02662226) .. (0.3125,0.01962524)
      .. controls (0.32291667,0.01262822) and (0.33333333,0.00872275) .. (0.34375,0.00615037)
      .. controls (0.35416667,0.00357799) and (0.36458333,0.0023555) .. (0.375,0.00158307)
      .. controls (0.38541667,0.00081064) and (0.39583333,0.0005111) .. (0.40625,0.00032623)
      .. controls (0.41666667,0.00014136) and (0.42708333,0.00008657) .. (0.4375,0.00005228)
      .. controls (0.44791667,0.000018) and (0.45833333,0.00001108) .. (0.46875,0.00000631)
      .. controls (0.47916667,0.00000154) and (0.48958333,0.00000103) .. (0.5,0.00000055);
  }
\end{scope}
\begin{scope}[xshift=236pt,yshift=48pt,y=1.06667pt]
  \foreach \t in {-40,-20,0,20,40}
    \draw[guide] (-.5,\t) node[left,text=black,inner sep=4pt] {$\t$} -- (.5,\t);
  \draw[guide] (0,-45) -- (0,45);
  \draw[axis] (-.5,45) -- (-.5,-45) -- (.5,-45);
  \draw[axis] (-.5,0) -- (.5,0);
  \xticksat{-45}
  \node[font=\normalsize] at (-.36,32) {$q(x)$};
  \foreach \s in {-1,1}{
    \draw[graph,scale=\s] (0,0)
      .. controls (0.02083333,0.78028771) and (0.04166667,1.56080928) .. (0.0625,2.38704563)
      .. controls (0.08333333,3.21328198) and (0.10416667,4.08527599) .. (0.125,5.04403594)
      .. controls (0.14583333,6.00279589) and (0.16666667,7.04793853) .. (0.1875,8.21906584)
      .. controls (0.20833333,9.39019315) and (0.22916667,10.68694736) .. (0.25,12.153316)
      .. controls (0.27083333,13.61968464) and (0.29166667,15.25538483) .. (0.3125,17.11352227)
      .. controls (0.33333333,18.97165972) and (0.35416667,21.05195236) .. (0.375,23.42080235)
      .. controls (0.39583333,25.78965235) and (0.41666667,28.44673204) .. (0.4375,31.476279)
      .. controls (0.45833333,34.50582596) and (0.47916667,37.90743548) .. (0.5,41.78864521);
  }
\end{scope}
\end{tikzpicture}
\caption{The kernel $F$ and the Dirac coefficient $q$, with $F(1/2)\approx 5.5\cdot 10^{-7}$ and $q(1/2)\approx 41.8$.}\label{profiles}
\end{figure}
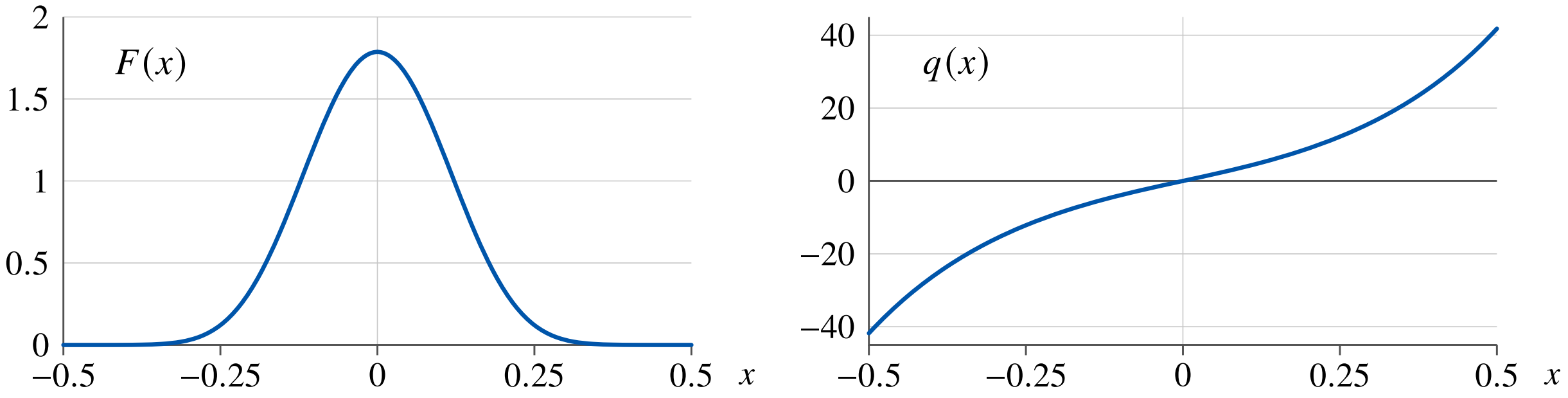

We take 
\[
q= - \frac{F'}{2F} 
\]
(see Figure~\ref{profiles} for graphs of $F$ and $q$). Why the factor $1/2$ in this logarithmic derivative? Because below we want the first component $u$ of a Dirac eigenfunction to be $u(x)=\sqrt{F(x)}e^{izx}$, so that $u^2$ is the integrand in \eqref{Fourier}. Then $u'=(iz-q)u$. Choose the second component $v$ to satisfy $(uv)'=iu^2$. Integrating over the line now gives $\Xi(z)=0$ if the product $uv$ vanishes at both ends. 

Write \(Y=(u,v)\), understood as a column vector. Define the Dirac operator on \(L^2(\mathbb R;\mathbb C^2)\) by 
\begin{equation}\label{Dirac}
 \boxed{\displaystyle
 \D=-i\begin{pmatrix}1&0\\0&-1\end{pmatrix}\frac{d}{dx}
       -i q(x)I+\begin{pmatrix}0&0\\1&0\end{pmatrix}},
 \qquad
 \operatorname{dom}\D=\{Y\in H^1(\R;\C^2):qY\in L^2(\mathbb R;\mathbb C^2)\}.
\end{equation}
The coefficient $q$ extends holomorphically to a strip about $\R$, as we show in Section~\ref{ends}. The coupling constant from the first component to the second is $1$, and the domain is independent of \(z\).

The coupling goes only one way, which already rules out symmetry for the Dirac operator $\D$, as the following calculation shows. Taking $Y=(\varphi,0)$ and $Z=(0,\varphi)$ with $0\ne\varphi\in C_c^\infty(\R;\C)$, we find
\[
 \langle\D Y,Z\rangle=\|\varphi\|_2^2\ne 0=\langle Y,\D Z\rangle.
\]
Here and below, angle brackets denote the $L^2$ inner product that is linear in the first variable. For scalar functions $\langle u,v\rangle=\int_\R u\overline v\,dx$, and for vector functions we sum over the components.

For the main theorem, let us denote parity and time reversal operations by
\[
 (\mathcal P Y)(x)=Y(-x),\qquad
 (\mathcal T Y)(x)=\overline{Y(x)}.
\]
A  generalized eigenfunction at \(z\in\C\) is a nonzero \(Y\in\operatorname{dom}(\mathcal D^k)\) satisfying \((\mathcal D-z)^kY=0\), for some \(k\geq1\). 

\begin{theorem}[Spectral interpretation of nontrivial Riemann zeta zeros]\label{main}
The Dirac operator $\D$ is closed, has compact resolvent and commutes with the antilinear involution $(\PT Y)(x)=\overline{Y(-x)}$. Its spectrum is discrete and, for each \(z\in\mathbb C\),
\[
 z\in\sigma(\D)\quad\Longleftrightarrow\quad \Xi(z)=0.
\]
If \(\lambda\) is a zero of order \(m\) of \(\Xi\), then \(\mathcal D\) has exactly one Jordan block at \(\lambda\), of size \(m\). Further, $\D$ is not boundedly similar to a normal operator. The generalized eigenfunctions of $\D$ span a dense subspace of $L^2(\R;\C^2)$.
\end{theorem}

The proof of Theorem~\ref{main} in Sections~\ref{ends} and~\ref{complete} is independent of the Riemann hypothesis (RH). 

The Hilbert--P\'olya conjecture \cite[p.~325]{L} seeks a selfadjoint operator whose eigenvalues encode the nontrivial zeros of the Riemann zeta function, so that selfadjointness would imply RH. Our Dirac operator is nonselfadjoint and cannot even be made selfadjoint by a bounded similarity. By Theorem~\ref{main}, though, RH is indeed equivalent to the reality of the spectrum of $\D$. This equivalence realizes one feature of P\'olya's original suggestion, as recalled in his 1982 letter to Odlyzko \cite{Po}.

Since $\D$ commutes with the antilinear involution $\PT$, any nonreal eigenvalues occur in complex conjugate pairs. This symmetry leaves open whether any such pairs occur for $\D$. For a class of $\PT$-symmetric Schr\"odinger operators, Shin \cite[Corollary~3]{Sh} proved that the eigenvalues are indeed all real.

Section~\ref{reflection} gives a wave interpretation of the eigenvalue condition. In Section~\ref{scalar}, we obtain the same spectrum as the Dirac operator, with the same algebraic multiplicities, from a scalar first order operator acting on functions of integral zero (Theorem~\ref{scalarthm}).

\paragraph{Relation to earlier work.}
Hedenmalm \cite[Theorems~3.3.1 and~3.3.3 and Remark~3.3.4]{H} gave a spectral interpretation of the zeros of $\Xi$ by a scalar second order boundary problem. At the end of Section~\ref{scalar} we show how to convert Hedenmalm's generalized eigenvalue problem into an ordinary eigenvalue problem for our scalar first order operator $T$ with compact resolvent. We also relate his eigenfunction to our scalar and Dirac eigenfunctions. The transformation depends on $z$ and hence does not establish an equivalence of operators. Table~\ref{comparison} compares his problem with both of ours.

\begin{table}[htbp]
\centering
\small
\caption{Three spectral interpretations of the zeta zeros. Here $m$ denotes the order of the corresponding zero of $\Xi$. A dash means that the paper states no such result.}\label{comparison}
\medskip
\renewcommand{\arraystretch}{1.28}
\tagpdfsetup{table/header-rows={1},table/header-columns={1}}
\setlength{\tabcolsep}{4pt}
\begin{tabularx}{\linewidth}{@{}l*{2}{>{\centering\arraybackslash}X}>{\centering\arraybackslash}p{.215\linewidth}@{}}
\toprule
\textbf{Feature} & \textbf{Hedenmalm} \cite{H} & \textbf{Dirac system} (Th.~\ref{main}) & \textbf{Scalar operator} (Th.~\ref{scalarthm}) \\
\midrule
Eigenproblem & Second order equation & First order system & First order equation \\
Interval & $(0,\infty)$ & $\R$ & $\R$ \\
Selection of eigenvalues & Decay faster than any power & Square integrability & Square integrability and zero integral \\
Geometric multiplicity & $1$ & $1$ & $1$ \\
Algebraic multiplicity & \textemdash & $m$ & $m$ \\
Compact resolvent & \textemdash & Yes & Yes \\
Generalized eigenfunctions are complete & \textemdash & Yes & Yes \\
\bottomrule
\end{tabularx}
\end{table}

In the operator pencil of Hedenmalm's boundary value problem \cite[Theorem~3.3.3]{H}, the spectral parameter $z$ multiplies a first order differential operator. In the eigenvalue equation $\D Y=zY$ for the Dirac operator \eqref{Dirac}, it multiplies the identity.

Yakaboylu \cite[Theorem 3.3 and Remark 3.6]{Y} obtained the zeros of \(\Xi\) as the point spectrum of an operator whose residual spectrum contains a half-plane. In his Hankel transform representation a single integral condition selects the eigenvalues of a first order equation. Section~\ref{scalar} compares the two scalar problems and shows how confinement at both ends gives compact resolvent and excludes all additional spectrum in our problem.

\begin{samepage}
Subsequent to the first Hexagon version of our \emph{Zeta zeros as 1-d Dirac eigenvalues} \cite{Lau}, Le Blanc \cite[Proposition~13.3]{LB} showed that his centered generator of translations has the same spectrum and Jordan block sizes as $i\D$. He too proved compactness of the resolvent and completeness of the generalized eigenfunctions.

Where does Riemann's kernel enter each construction? Le Blanc factors out the closed linear span of all translates of $k_0$ in a weighted $L^2$ space, where $2k_0(2x)=F(x)$ \cite[(9.5), Theorem~9.2]{LB}. In our Dirac system the kernel enters directly through the potential $q=-F'/(2F)$. We thus obtain a local first order differential operator on the usual $L^2$ space, with explicit eigenfunctions.
\par\end{samepage}

Contreras-Hip and Ingram \cite[Theorem~7.12]{CI} use the distribution of the range of a Brownian bridge to construct a selfadjoint operator with compact resolvent whose eigenvalues are the zeros of $\Xi$, counted with multiplicity. To construct their Hilbert space they use the reality of the zeros of $\Xi$, invoking their Theorem~1.1.

\section{How the two ends select a zero (proof of Theorem~\ref{main})}\label{ends}

For the benefit of readers coming from spectral theory, we include proofs of Riemann's classical Fourier formula \eqref{Fourier} and of the positivity and evenness of its kernel $F$. We then study $q$ and derive the eigenvalue condition. Solving the inhomogeneous problem will rule out extra spectrum and give the multiplicities. 

\proofstep{Riemann's Fourier formula and its kernel} 
We first prove \eqref{Fourier} for $\im z<-\tfrac12$. In this half-plane $s=\tfrac12+iz$ satisfies $\re s=\tfrac12-\im z>1$, so that $\zeta(s)=\sum_{m=1}^\infty m^{-s}$. When we insert \eqref{kernel} into \eqref{Fourier}, absolute convergence justifies termwise integration, as the substitution below shows. Writing $e^{2izx}=e^{(2s-1)x}$ and substituting $w=\pi m^2e^{4x}$, we find that the contribution of the $m$-th term in \eqref{kernel} to $\int_\R F(x)e^{2izx}\,dx$ is
\[
 \pi^{-s/2}m^{-s}\int_0^\infty (2w-3)w^{s/2}e^{-w}\,dw
 =\tfrac12s(s-1)\pi^{-s/2}\Gamma(s/2)m^{-s},
\]
where the last step uses $\Gamma(a+1)=a\Gamma(a)$. Summing over $m$ yields $\xi(s)=\xi(\tfrac12+iz)=\Xi(z)$, establishing \eqref{Fourier} in the half-plane $\im z<-\tfrac12$.

To extend \eqref{Fourier} to all $z\in\C$, we need decay of $F$ at both ends. By \eqref{kernel}, $F$ decays faster than every exponential at $+\infty$. At $-\infty$ we use the evenness of $F$, which we now verify. Put
\[
 \theta(t)=\sum_{m\in\mathbb Z}e^{-\pi m^2t}\quad(t>0),\qquad G(x)=e^x\theta(e^{4x}).
\]
Jacobi's identity $\theta(1/t)=\sqrt t\,\theta(t)$ makes $G$ even. Termwise differentiation yields $4F=G''-G$, and so $F$ too is even, and decays faster than every exponential as $|x| \to \infty$. Thus the Fourier integral is entire in $z$. Since $\Xi$ is entire, \eqref{Fourier} follows by analytic continuation from the half-plane. For further background on $\zeta$ and $\xi$, see Edwards \cite[Chapters~1 and~9]{E}.

The evenness and positivity of $F$ are classical (see Csordas \cite[Theorem~2.1]{Cs}, who credits P\'olya). For positivity, let $x\geq0$ and note each summand in \eqref{kernel} is positive since $2\pi m^2e^{4x}>3$. Hence $F>0$ on $\R$. Changing $x$ to $-x$ in \eqref{Fourier} shows that $\Xi(-z)=\Xi(z)$. In particular $\Xi$ is real on $\R$ and $\Xi(0)=\int_\R F(x)\,dx>0$. Put
\[
 Q=-\tfrac12\log F,
\]
so that $Q$ is even and $q=Q'$ is odd.

To prove that \(q\) extends holomorphically to a strip about \(\mathbb R\), we now allow \(x\) to be complex in \eqref{kernel}. The series converges locally uniformly in \(|\operatorname{Im}x|<\pi/8\), since \(\operatorname{Re}(e^{4x})>0\) there. Hence \(F\) is holomorphic in this strip. On smaller closed strips the first term dominates as $\re x\to+\infty$, giving
\[
 F(x)=8\pi^2 e^{9x-\pi e^{4x}}\big(1+O(e^{-4\re x})\big)
 \quad(\re x\longrightarrow+\infty).
\]
The asymptotic formula for \(F(x)\) as \(\operatorname{Re}x\to-\infty\) is obtained by replacing \(x\) with \(-x\) on the right-hand side, by evenness of $F$. Notice that the asymptotic formula excludes zeros of $F$ near both ends of each smaller strip. Positivity on the intervening compact real interval lets us narrow the strip to exclude all zeros. Hence $q$ is holomorphic on a sufficiently narrow strip. Its reality and oddness on $\R$ give the $\PT$ symmetry of $\D$. On a still smaller strip, Cauchy's estimates justify differentiating the asymptotic formula to obtain
\begin{equation}\label{tails}
 q(x)=2\pi e^{4x}-\tfrac92+O(e^{-4x}),\qquad q'(x)=8\pi e^{4x}+O(e^{-4x})
 \quad (x\longrightarrow+\infty).
\end{equation}

\proofstep{The operator domain and compact embedding}%
The domain of \(\mathcal D\) is \(\mathcal V\oplus\mathcal V\), where
\[
\mathcal V=\{u\in H^1(\mathbb R;\mathbb C):qu\in L^2(\mathbb R;\mathbb C)\},\qquad
\|u\|_{\mathcal V}^2=\|u\|_{H^1}^2+\|qu\|_2^2.
\]
This $\V$ is complete: for a Cauchy sequence $(u_n)$ in $\V$, we may write $u_n\to u$ in $H^1(\R;\C)$ and $qu_n\to v$ in $L^2(\R;\C)$, so that local boundedness of $q$ implies $v=qu$. Thus $u_n\to u$ in $\V$, proving completeness.

Write $\|\cdot\|_2$ for the $L^2$ norm of scalar or vector valued functions. We use $\|\cdot\|$ for the operator norm from $L^2$ to $L^2$, even when the range lies in $\V$ or $\V\oplus\V$. For linear functionals on $L^2$, $\|\cdot\|$ denotes the corresponding dual norm.

The diagonal entries of $\D$ are
\[
 A=-i(\partial_x+q) \quad \text{and} \quad B=i(\partial_x-q).
\]
The graph norms of \(A\) and \(B\) are \(\big(\|u\|_2^2+\|(\partial_x\pm q)u\|_2^2\big)^{\!1/2}\) respectively. For $u\in C_c^\infty(\R;\C)$ integration by parts gives
\[
 \|(\partial_x\pm q)u\|_2^2=\|u'\|_2^2+\|qu\|_2^2\mp\int_\R q'|u|^2\,dx.
\]
Since $|q'|\leq q^2/2+C$ by \eqref{tails} and oddness of $q$, we obtain
\[
 \|u'\|_2^2+\tfrac12\|qu\|_2^2\leq\|(\partial_x\pm q)u\|_2^2+C\|u\|_2^2.
\]
The estimate extends to $\V$ by cutoff and mollification. Taking the plus sign for $u\in\V$ and the minus sign for $v\in\V$, we obtain the graph norm estimates
\begin{equation}\label{graph}
\begin{aligned}
 \|u\|_{\V}&\leq C(\|u\|_2+\|Au\|_2),\\
 \|v\|_{\V}&\leq C(\|v\|_2+\|Bv\|_2).
\end{aligned}
\end{equation}
The reverse bounds follow from the triangle inequality, and so both graph norms are equivalent to $\|\cdot\|_{\V}$. Hence $\V$ is complete in each graph norm and so $A$ and $B$ are closed. Since the coupling is bounded, $\D$ is also closed.

The embedding \(\mathcal V\hookrightarrow L^2(\mathbb R;\mathbb C)\) is compact by Rellich compactness on finite intervals and the tail estimate
\[
\int_{|x|>R}|u|^2\,dx
\leq\frac{\|qu\|_2^2}{q(R)^2}
\]
for sufficiently large \(R\), by \eqref{tails} and oddness of \(q\).

We next show that \(\mathcal V\) is the maximal domain for each differential expression. Suppose \(u,(\partial_x\pm q)u\in L^2(\mathbb R;\mathbb C)\). Then \(u\in H^1_{\rm loc}(\mathbb R;\mathbb C)\). Choose \(\chi\in C_c^\infty(\mathbb R;\mathbb C)\) equal to \(1\) near zero. Applying \(\partial_x\pm q\) to \(\chi(x/R)u\) introduces just one extra term, \(R^{-1}\chi'(x/R)u\), bounded in \(L^2\) uniformly for \(R\geq1\). Thus \eqref{graph} bounds \(\chi(x/R)u\) uniformly in \(\V\). Since the cutoff equals one on intervals expanding to \(\R\), we conclude that \(u\in\V\).

We shall later use maximality in the following form. If \(u,f\in L^2(\mathbb R;\mathbb C)\) satisfy \((A-z)u=f\) or \((B-z)u=f\) in the sense of distributions, then \(u\) belongs to the maximal domain of \(A\) or \(B\), respectively, and so \(u\in\mathcal V\), meaning that \(u'\) and \(qu\) are separately square integrable. In particular, every square integrable distributional solution \(Y=(u,v)\) of the eigenvalue equation belongs to \(\operatorname{dom}\mathcal D\), since \(Au=zu\) and \(Bv=zv-u\) both belong to \(L^2(\mathbb R;\mathbb C)\). Hence \(qY\in L^2(\mathbb R;\mathbb C^2)\). 

\proofstep{Eigenvalues \texorpdfstring{$\Longrightarrow$}{⟹} Riemann zeta zeros}%
The two diagonal equations have reciprocal integrating factors, as follows. For \(z\in\mathbb C\) put
\[
h_z(x)=e^{-Q(x)+izx}=\sqrt{F(x)}e^{izx}.
\]
Since 
\[
\frac{h_z'}{h_z}=iz-q ,
\]
the equations \((A-z)u=0\) and \((B-z)v=0\) reduce to \((u/h_z)'=0\) and \((h_zv)'=0\), respectively. By the asymptotic decay of \(F\) and the growth of \(q\) in \(\eqref{tails}\), we see that \(h_z\in\mathcal V\) and that \(1/h_z\) grows at both ends.

Now suppose \(Y=(u,v)\) is an eigenfunction of \(\mathcal D\) with eigenvalue \(z\), so that
\[
(A-z)u=0,\qquad (B-z)v=-u.
\]
The first equation gives \(u=ch_z\) for some \(c\neq0\), since if $c=0$ then \(v\) would be a nonzero multiple of \(1/h_z\), contradicting square integrability. Dividing the eigenfunction by \(c\), we may therefore assume \(u=h_z\).

Since \(v\in H^1(\mathbb R;\mathbb C)\) is bounded and \(h_z\) tends to zero at both ends, the product \(h_zv\) vanishes at both ends. The second equation $(B-z)v=-u$ and the condition at $-\infty$ now yield
\begin{equation}\label{primitive}
 (h_z v)'=i h_z^2,\qquad
 v(x)=\frac{i}{h_z(x)}\int_{-\infty}^x h_z(s)^2\,ds .
\end{equation}
Integration of $(h_z v)'=i h_z^2$ implies that
\[
0=-i\int_{\mathbb R}(h_zv)'(s)\,ds
= \int_{\mathbb R} h_z(s)^2 \,ds
=\int_{\mathbb R}F(s)e^{2izs}\,ds
=\Xi(z)
\]
by Riemann's formula \eqref{Fourier}. Thus $\rho=\tfrac12+iz$ is a nontrivial zero of $\zeta$. 

We have thus identified the only possible eigenfunction, up to normalization. To prove the converse, we must still show that whenever $\Xi(z)=0$, the function $v$ in \eqref{primitive} belongs to $\V$. We shall do so by solving the two inhomogeneous equations in turn, which will also enable us to construct the resolvent.

\proofstep{A uniformly bounded right inverse for \texorpdfstring{$A-z$}{A − z}}%
Put $y=\im z$. By oddness of $q$ and its growth at $\pm \infty$, we can choose a point $x_0=x_0(y)$ such that $q(x_0)=-y$. The usual integrating factor $1/h_z$ reduces $(A-z)u=f$ to $(u/h_z)'=if/h_z$. Thus for $f\in L^2(\R;\C)$ we define
\[
 (U_z f)(x)=i h_z(x)\int_{x_0}^x \frac{f(s)}{h_z(s)}\,ds .
\]
We shall show that $U_z:L^2(\R;\C)\to\V$ is a right inverse for $A-z:\V\to L^2(\R;\C)$ and that $\|U_z f\|_2\leq C\|f\|_2$ with $C$ independent of $z$.

Let 
\[
M=\int_\R [1-q'(x)]_+\,dx<\infty .
\]
For $r\geq0$ we have
\[
\begin{aligned}
\pm\big(q(x_0\pm r)+y\big)
&=\int_0^r q'(x_0\pm t)\,dt\\
&\geq\int_0^r\big(1-[1-q'(x_0\pm t)]_+\big)\,dt\\
&\geq r-M.
\end{aligned}
\]
Since \((\log|h_z|)'=-(q+y)\), the preceding inequality implies
\[
\frac{d}{dr}\log|h_z(x_0\pm r)|\leq M-r.
\]
For \(s\) between \(x_0\) and \(x\), put \(a=|s-x_0|\) and \(b=|x-x_0|\), so that \(b-a=|x-s|\). Integrating from \(a\) to \(b\), we obtain
\[
\begin{aligned}
\log\left|\frac{h_z(x)}{h_z(s)}\right|
&\leq M(b-a)-\tfrac12(b^2-a^2)\\
&\leq M|x-s|-\tfrac12|x-s|^2.
\end{aligned}
\]
Hence
\[
|h_z(x)/h_z(s)|\leq e^{-|x-s|^2/2+M|x-s|}.
\]
Putting \(K(t)=e^{-t^2/2+M|t|}\), we have \(K\in L^1(\mathbb R)\) and
\[
|U_zf|\leq K*|f|.
\]
Hence Young's convolution inequality yields \(\|U_z f\|_2\leq\|K\|_1\|f\|_2\) uniformly in \(z\), so that $U_z$ is uniformly $L^2$-bounded. Moreover, \(u=U_zf\) satisfies \((u/h_z)'=if/h_z\), and so \((A-z)u=f\) in the sense of distributions. Maximality of the domain now implies that \(u\in\mathcal V\). Thus \((A-z)U_z=I\) on \(L^2(\R;\C)\), so that $U_z$ is a right inverse. 

\proofstep{A left inverse for \texorpdfstring{$B-z$}{B − z} and solvability of the second equation}%
To construct the resolvent we must solve $(\D-z)(u,v)=(f,g)$. The first equation leaves a free constant $a$ in $u=U_z f+a h_z$. How should we choose $a$ so that the second equation $(B-z)v=g-u$ is solvable?

More generally, given $k\in L^2(\R;\C)$, we seek $v\in\V$ satisfying
\[
 (B-z)v=k.
\]
As we saw above, the homogeneous equation has only the zero solution in $\V$. We shall show that the inhomogeneous equation is solvable precisely when $k$ satisfies one linear condition.

To identify this condition, we use the bilinear pairing without complex conjugation
\[
[u,v]=\langle u,\overline v\rangle=\int_\R uv\,dx.
\]
For $u,v\in\V$ integration by parts yields
\[
 [(A-z)u,v]=[u,(B-z)v].
\]
Let \(U_z^{\rm t}\) denote the transpose of \(U_z\) with respect to this pairing. Since \([u,v]=\langle u,Jv\rangle\) with \(Jv=\overline v\), we have \(U_z^{\rm t}=JU_z^*J\) and hence \(\|U_z^{\rm t}\|=\|U_z\|\). To see how the right inverse for \(A-z\) yields a left inverse for \(B-z\), take \(f\in L^2(\R;\C)\) and \(v\in\V\). Then
\[
[f,v]=[(A-z)U_zf,v]
=[U_zf,(B-z)v]
=[f,U_z^{\rm t}(B-z)v].
\]
Since \(f\) is arbitrary, \(U_z^{\rm t}\) is a left inverse for \(B-z\), meaning that
\[
 U_z^{\rm t}(B-z)v=v\qquad(v\in\V).
\]
Consequently the only possible solution of \((B-z)v=k\) is \(v=U_z^{\rm t}k\). When does this candidate solve the equation?

If $v$ solves the equation, then necessarily
\[
 [h_z,k]=[h_z,(B-z)v]=[(A-z)h_z,v]=0.
\]
Conversely, suppose $[h_z,k]=0$ and put $v=U_z^{\rm t}k$. For each test function $\varphi$, the right inverse property $(A-z)U_z=I$ implies that $U_z(A-z)\varphi-\varphi$ belongs to $\ker(A-z)=\C h_z$. Pairing with $k$ therefore yields
\[
 [(A-z)\varphi,v]=[U_z(A-z)\varphi,k]=[\varphi,k].
\]
Thus $(B-z)v=k$ in the sense of distributions. Boundedness of $U_z^{\rm t}$ gives $v\in L^2(\R;\C)$, and so $Bv=k+zv$ is square integrable. Maximality now implies $v\in\V$.

\begin{figure}[p]
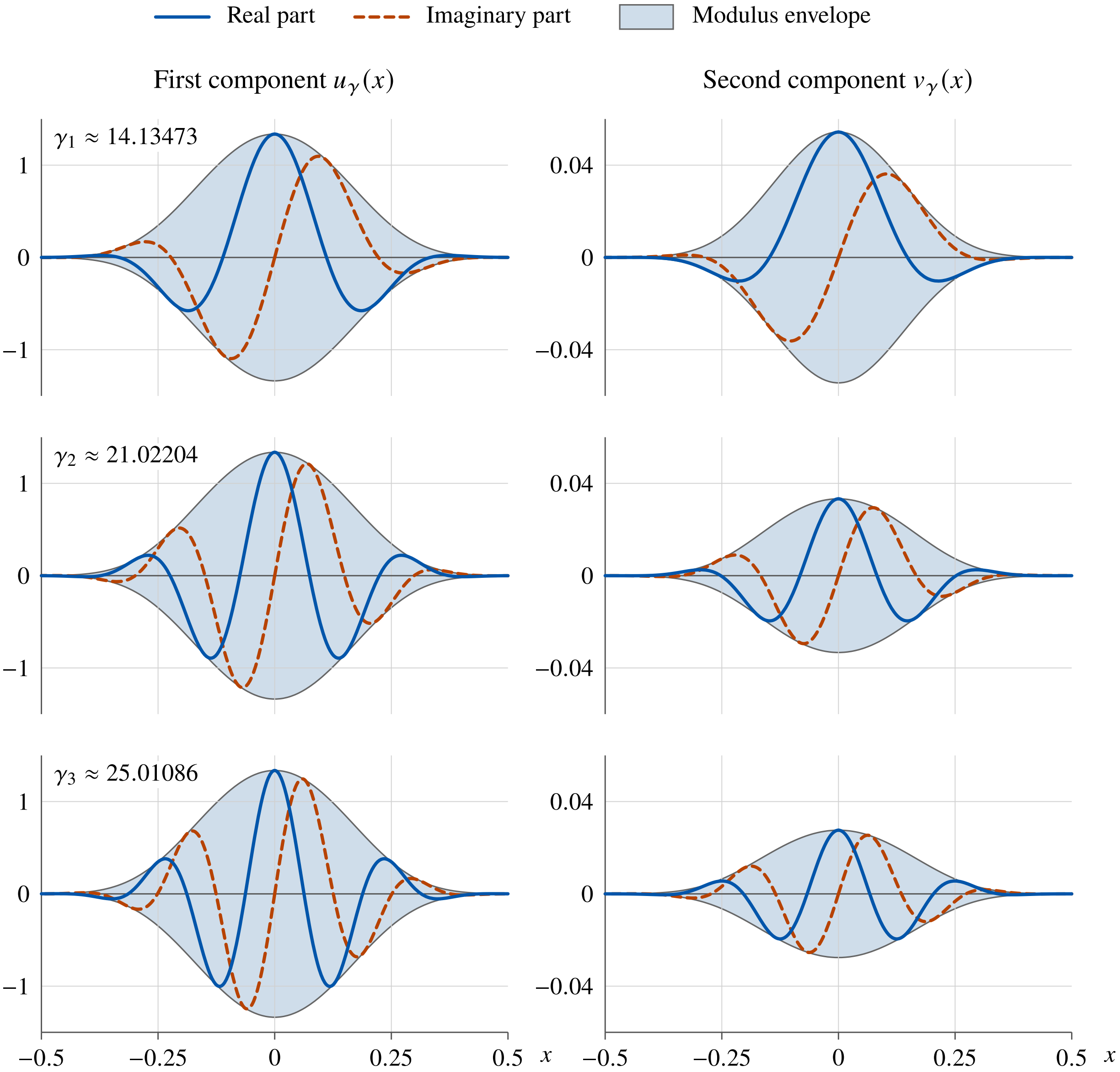

\capstart
\centering
\definecolor{waveorange}{RGB}{183,66,0}
\definecolor{wavefill}{RGB}{207,221,234}

\caption[Dirac eigenfunctions at the first three positive eigenvalues]{\small
Dirac eigenfunctions at the first three positive eigenvalues.
As the eigenvalue $\gamma$ increases, more oscillations fit under exactly the same envelope in the left column, since $u_\gamma(x)=h_\gamma(x)=\sqrt{F(x)}e^{i\gamma x}$.
With this normalization, the real part of each component is even and the imaginary part is odd. The second component is smaller than it looks: the vertical scale on the right has been magnified by a factor of $25$. From top to bottom, the norm ratio $\|v_\gamma\|_2/\|u_\gamma\|_2$ of the second component to the first is approximately $3.78\%$, $2.44\%$ and $2.04\%$.
\par\smallskip\noindent\parbox{\linewidth}{%
\emph{What keeps the second component from blowing up at $+\infty$?} An exact balance in the first component! For real $\gamma$, the cross term integrates to zero by oddness, and so
\[
 \Xi(\gamma)=\int_\R u_\gamma(x)^2\,dx
 =\|\re u_\gamma\|_2^2-\|\im u_\gamma\|_2^2 .
\]
Thus if the two curves in the left column did not have \emph{exactly the same $L^2$ norm}, formula~\eqref{primitive} would force the modulus of the second component $v_\gamma$ to tend to infinity as $x \to \infty$.}
\par\smallskip
The plots were generated directly from the explicit formulas for the eigenfunctions, using the known values of the first three positive zeros of $\Xi$. To improve numerical stability we evaluated \eqref{primitive} by Gauss--Legendre quadrature, replacing~$\int_{-\infty}^x$~by~$-\int_x^\infty$ when $x\geq0$.}\label{eigenfunctions}
\end{figure}

\proofstep{Riemann zeta zeros \texorpdfstring{$\Longrightarrow$}{⟹} eigenvalues}%
Now suppose \(z=\lambda\) is a zero of \(\Xi\). Then
\[
[h_\lambda,h_\lambda]=\Xi(\lambda)=0
\]
by \(\eqref{Fourier}\). Thus the solvability condition holds with \(k=-h_\lambda\), and so \(v_\lambda=-U_\lambda^{\rm t}h_\lambda\) belongs to \(\mathcal V\) and satisfies
\[
(B-\lambda)v_\lambda=-h_\lambda.
\]
Since \((A-\lambda)h_\lambda=0\), we conclude that \(Y_\lambda=(h_\lambda,v_\lambda)\) is an eigenfunction of \(\mathcal D\) with eigenvalue \(\lambda\) (see Figure~\ref{eigenfunctions}). In particular, by \eqref{primitive},
\[
 v_\lambda(x)=-(U_\lambda^{\rm t}h_\lambda)(x)
 =\frac{i}{h_\lambda(x)}\int_{-\infty}^x h_\lambda(s)^2\,ds.
\]

\proofstep{The resolvent and exclusion of other spectrum}%
The construction of the resolvent rests on a simple observation. The first equation \((A-z)u=f\) leaves one free parameter, while the second equation \((B-z)v=g-u\) imposes a single solvability condition. As we now show, the coefficient of the free parameter in that condition is precisely $\Xi(z)$. Thus the same function whose zeros characterize the eigenvalues appears naturally in the denominator of the resolvent formula.

\begin{samepage}
Given $f,g\in L^2(\R;\C)$, we seek $u,v\in\V$ satisfying $(\D-z)(u,v)=(f,g)$. The general solution of $(A-z)u=f$ is $u=U_z f+a h_z$ with $a\in\C$. The solvability condition for $(B-z)v=g-u$ reads
\[
 0=[h_z,g-u]=[h_z,g-U_z f]-a\Xi(z),
\]
and hence
\[
 a\Xi(z)=[h_z,g-U_z f].
\]
\end{samepage}
If $\Xi(z)\ne0$, then this condition determines $a$ uniquely and we obtain
\begin{equation}\label{inverse}
 u=U_zf+h_z\frac{[h_z,g-U_zf]}{\Xi(z)},\qquad
 v=U_z^{\rm t}(g-u).
\end{equation}
The resolvent $R_{\D}(z)\coloneqq(\D-z)^{-1}$ mapping $(f,g)$ to $(u,v)$ is bounded on $L^2(\R;\C^2)$ by \eqref{inverse}, since $U_z$ and $U_z^{\rm t}$ are bounded. Thus every $z$ with $\Xi(z)\ne0$ belongs to the resolvent set of $\D$. Since every zero of \(\Xi\) is an eigenvalue, we conclude that the spectrum is exactly the zero set of \(\Xi\):
\[
\sigma(\mathcal D)=\sigma_p(\mathcal D)=\{z\in\mathbb C:\Xi(z)=0\},
\]
where \(\sigma_p(\mathcal D)\) denotes the point spectrum. The zero set has no finite accumulation point because \(\Xi\) is entire and not identically zero.

For fixed $z$ with $\Xi(z)\ne0$, substituting $Au=f+zu$ and $Bv=g-u+zv$ into the graph norm estimates \eqref{graph} shows that $R_{\D}(z)$ maps bounded sets in $L^2(\R;\C^2)$ into bounded sets in $\V\oplus\V$. The compact embedding $\V\hookrightarrow L^2(\R;\C)$ then yields compactness of $R_{\D}(z)$. Compactness of the resolvent ensures that each eigenvalue has finite algebraic multiplicity. Thus the spectrum is discrete.

\proofstep{Zero orders and Jordan blocks}%
To determine the algebraic multiplicities of the eigenvalues, we examine the growth of the resolvent near each zero of $\Xi$. We first establish the two-sided norm estimate
\begin{equation}\label{res}
 \frac{\Xi(iy)}{|\Xi(z)|}\leq\|R_{\D}(z)\|\leq
 C\left(1+\frac{\Xi(iy)}{|\Xi(z)|}\right)
\end{equation}
when $\Xi(z)\ne0$, where $y=\im z$ and $C$ is independent of $z$. Both bounds will be useful again in Section~\ref{complete}.

Recall that $|h_z|=h_{iy}$, and hence by Riemann's formula \eqref{Fourier},
\[
 \|h_z\|_2^2=\int_\R F(x)e^{-2yx}\,dx=\Xi(iy).
\]
For the lower bound in \eqref{res}, choose $f=0$ and $g=\overline{h_z}$ in \eqref{inverse}. Then
\[
 u=h_z\frac{[h_z,\overline{h_z}]}{\Xi(z)}
   =h_z\frac{\|h_z\|_2^2}{\Xi(z)},
\]
and so
\[
 \|R_{\D}(z)\|\geq\frac{\|u\|_2}{\|g\|_2}
 =\frac{\|h_z\|_2^2}{|\Xi(z)|}
 =\frac{\Xi(iy)}{|\Xi(z)|}.
\]

For the upper bound, recall that $U_z$ and hence its transpose are uniformly bounded on $L^2(\R;\C)$. Thus \eqref{inverse} yields that 
\[
\begin{aligned}
 \|u\|_2&\leq C\|f\|_2+
 \frac{\|h_z\|_2^2}{|\Xi(z)|}\big(\|g\|_2+C\|f\|_2\big),\\
 \|v\|_2&\leq C\big(\|g\|_2+\|u\|_2\big).
\end{aligned}
\]
Substituting the first inequality into the second and using $\|h_z\|_2^2=\Xi(iy)$ proves the upper bound in \eqref{res}.

Now suppose $\lambda$ is a zero of order $m$ of $\Xi$. As $z\to\lambda$ we have
\[
 |\Xi(z)|\asymp |z-\lambda|^m,\qquad
 \Xi(iy)\longrightarrow\|h_\lambda\|_2^2>0.
\]
Consequently \eqref{res} implies that
\[
 \|R_{\D}(z)\|\asymp |z-\lambda|^{-m}.
\]
Thus $(z-\lambda)^m R_{\D}(z)$ is bounded in a punctured neighborhood of $\lambda$, and so extends holomorphically across $\lambda$ by the removable singularity theorem. Moreover, the lower bound in \eqref{res} ensures that the extension is nonzero at $\lambda$. Hence the resolvent has a pole of order exactly $m$.

\begin{samepage}
How does the order of the pole determine the size of the largest Jordan block? The key is to isolate the part of the resolvent responsible for the pole. Let $P_\lambda$ be the spectral projection onto the generalized eigenspace at $\lambda$, which is finite dimensional since $\D$ has compact resolvent. By the Riesz decomposition theorem, the resolvent on the complementary invariant subspace $\ker P_\lambda$ is holomorphic at $\lambda$. Thus the pole arises entirely from the restriction of $\D$ to the generalized eigenspace.
\par\nobreak
On this finite dimensional space write $\D=\lambda I+N_\lambda$, where $N_\lambda$ is nilpotent, say $N_\lambda^\ell=0$ and $N_\lambda^{\ell-1}\ne0$. Expanding $\big(N_\lambda-(z-\lambda)I\big)^{\!-1}$ there by a finite geometric series and adding the contribution from $\ker P_\lambda$, we obtain on $L^2(\R;\C^2)$
\begin{equation}\label{laurent}
 R_{\D}(z)=-\sum_{j=0}^{\ell-1}\frac{N_\lambda^jP_\lambda}{(z-\lambda)^{j+1}}+H_\lambda(z),
\end{equation}
where $H_\lambda(z)=R_{\D}(z)(I-P_\lambda)$ extends holomorphically across $\lambda$. Since $N_\lambda^{\ell-1}P_\lambda\ne0$, the pole has order $\ell$. By the Jordan canonical form of $N_\lambda$, the largest Jordan block also has size $\ell$. Thus the order of the pole equals the size of the largest Jordan block, and we have already shown that this order is $m$.
\par\end{samepage}

Finally, as we saw in deriving \(\eqref{primitive}\), every eigenfunction at \(\lambda\) is a multiple of \(Y_\lambda=(h_\lambda,v_\lambda)\). Thus the eigenspace is one dimensional. Each Jordan block at \(\lambda\) contributes one dimension to the eigenspace, and so there can be only one block. By the preceding argument, its size is \(m\).

\begin{remark}
The well known conjecture that all nontrivial zeros of $\zeta$ are simple is equivalent to the algebraic simplicity of every eigenvalue of $\D$.
\end{remark}

\begin{remark}
Assuming the Riemann hypothesis, the positive eigenvalues $0<\gamma_1\leq\gamma_2\leq\cdots$ of $\D$, counted with algebraic multiplicity, satisfy
\[
 \gamma_n\sim\frac{2\pi n}{\log n}
 \qquad\text{and}\qquad
 \gamma_{n+1}-\gamma_n\to0
 \qquad(n\to\infty).
\]
The first assertion follows by inverting the Riemann--von Mangoldt asymptotic $N(T)\sim (T\log T)/(2\pi)$ for the number of positive eigenvalues up to $T$. For the second, Goldston and Gonek \cite[Corollary~1, (1.10)]{GG} show under RH that $\gamma_{n+1}-\gamma_n\leq(\pi+o(1))/\log\log\gamma_n$.
\end{remark}

\section{Instability and completeness (proof of Theorem~\ref{main} continued)}\label{complete}

In Section~\ref{ends} we used the resolvent estimate \eqref{res} near each eigenvalue to determine its multiplicity. We now use the lower bound on the imaginary axis to rule out bounded similarity to a normal operator. The upper bound in \eqref{res} will then allow us to prove completeness of the generalized eigenfunctions in $L^2(\R;\C^2)$.

\proofstep{No bounded similarity to a normal operator}%
Since $\Xi(iy)=\|h_{iy}\|_2^2>0$, the lower bound in \eqref{res} reads $\|R_{\D}(iy)\|\geq1$ for all real $y$. Suppose $\D=SNS^{-1}$, where $N$ is a normal operator on $L^2(\R;\C^2)$ and $S$ is a bounded operator on the same space with bounded inverse. Then $\sigma(N)=\sigma(\D)$ lies in the strip $|\im z|\leq\tfrac12$, since the nontrivial zeros of $\zeta$ lie in the critical strip. For $|y|>\tfrac12$, normality of $N$ gives, by the spectral theorem,
\[
 \|(N-iy)^{-1}\|
 =\frac{1}{\operatorname{dist}(iy,\sigma(N))}
 \leq\frac{1}{|y|-\tfrac12}.
\]
Consequently,
\[
 \|R_{\D}(iy)\|
 \leq\|S\|\,\|(N-iy)^{-1}\|\,\|S^{-1}\|
 \leq\frac{\|S\|\,\|S^{-1}\|}{|y|-\tfrac12},
\]
contradicting the lower bound as $|y|\to\infty$.

\begin{remark}
The spectral projections illustrate how far $\D$ is from being selfadjoint. For a selfadjoint operator every nonzero spectral projection has norm one. For $\D$, as we now show, the projection norms at simple eigenvalues $\lambda$ grow at least exponentially in $|\re\lambda|$.

Let $\lambda=a+ib$ be a simple zero of $\Xi$. Then $\ell=1$ in \eqref{laurent}, and so the only singular term is $P_\lambda/(\lambda-z)$. Hence $(\lambda-z)R_{\D}(z)\to P_\lambda$ in operator norm as $z\to\lambda$. Since $|\Xi(z)|/|z-\lambda|\to|\Xi'(\lambda)|$ and $\Xi(iy)\to\Xi(ib)$, multiplying \eqref{res} by $|z-\lambda|$ and passing to the limit yields
\[
 \frac{\Xi(ib)}{|\Xi'(\lambda)|}\leq\|P_\lambda\|\leq C\frac{\Xi(ib)}{|\Xi'(\lambda)|}.
\]
By evenness and positivity of $F$, we have $\Xi(ib)=\int_\R F(x)\cosh(2bx)\,dx\geq\Xi(0)>0$.
Write $\Xi(r+iy)=\xi(s)$ with $s=\tfrac12-y+ir$. Stirling's formula for $\Gamma(s/2)$ and polynomial growth of $\zeta$ in vertical strips yield, uniformly for $y$ in any fixed bounded interval,
\begin{equation}\label{decay}
 |\Xi^{(j)}(r+iy)|\leq C(1+|r|)^C e^{-\pi |r|/4}
 \qquad(|r|\geq1,\ j=0,1),
\end{equation}
where for $j=1$ we apply Cauchy's formula on a circle of fixed radius. Since $|b|<\tfrac12$, the lower bound and \eqref{decay} with $j=1$ and $y=b$ imply $\|P_\lambda\|\geq c(1+|a|)^{-C}e^{\pi |a|/4}$ for $|a|\geq1$.
\end{remark}

\proofstep{Completeness and the growth of entire functions}%
To prove completeness of the generalized eigenfunctions of \(\mathcal D\), we must show that any vector \(G\in L^2(\mathbb R;\mathbb C^2)\) that is orthogonal to all of them must be the zero vector. The idea is to exploit the analyticity of the resolvent. As we explain below, orthogonality ensures that for each \(X\in L^2(\mathbb R;\mathbb C^2)\) the function
\[
p(z)=\langle R_{\mathcal D}(z)X,G\rangle
\]
extends to an entire function.

The following lemma, together with the resolvent estimate \(\eqref{res}\), will enable us to conclude that \(p\) is constant, from which we shall deduce that \(G=0\).

\begin{lemma}[A growth criterion for constancy]\label{growth}
Let $0\leq\nu<1$. If $p$ is entire and satisfies $|\Xi(z)p(z)|\leq C(1+|y|)^\nu\Xi(iy)$ for all $z=\tau+iy\in\C$, then $p$ is constant.
\end{lemma}

\begin{proof}
To prepare for an application of the Phragmén–Lindelöf theorem, we first show that \(p\) has order at most one. By the functional equation and Stirling's formula, $\log\Xi(iy)=O(|y|\log|y|)$ as $|y|\to\infty$. By \eqref{Fourier} we have $|\Xi(z)|\leq\Xi(iy)$, and so $\Xi$ and, by hypothesis, $\Xi p$ have order at most one. The same holds for their entire quotient $p$ by Levin's quotient theorem \cite[Lecture~2, Theorem~1, p.~13]{Lev}.

We next estimate $p$ near the imaginary axis. For $|y|\geq2$ put $\sigma=\tfrac12+|y|$. By the functional equation, conjugation and the Euler product,
\[
 \frac{\Xi(iy)}{|\Xi(z)|}
 =\frac{\xi(\sigma)}{|\xi(\sigma+i\tau)|}
 \leq \zeta(2)^2\frac{\Gamma(\sigma/2)}{|\Gamma((\sigma+i\tau)/2)|}.
\]
For $a\geq1$ and $b\in\R$ the gamma product yields
\[
 \frac{\Gamma(a)}{|\Gamma(a+ib)|}
 =\prod_{k\geq0}\left(1+\frac{b^2}{(a+k)^2}\right)^{\!1/2}
 \leq e^{b^2/a},
\]
since $\sum_{k\geq0}(a+k)^{-2}\leq2/a$. Taking \(a=\sigma/2\) and \(b=\tau/2\) and applying the hypothesis of the lemma, we obtain
\[
|p(z)|\leq C(1+|y|)^\nu e^{C\tau^2/|y|}
\qquad (|y|\geq2).
\]

To obtain a polynomial growth bound for \(p\) throughout the right half-plane, we apply the Phragmén–Lindelöf theorem to sectors approaching that half-plane. Consider the rays \(\arg z=\pm(\pi/2-\delta)\) with \(0<\delta\leq\pi/4\). There $\tau^2/|y|=\tau\tan\delta\leq2\delta\tau$. Thus
\[
 \left|\frac{p(z)}{(1+z)^\nu}e^{-2C\delta z}\right|\leq C_0
\]
on both rays, with $C_0$ independent of $\delta$ since the portions with $|y|<2$ lie in a fixed disk. Here the branch of $(1+z)^\nu$ is chosen to be real on the positive axis. The function inside the absolute value signs has order at most one, since its modulus is bounded by $|p(z)|$ throughout the sector. As the sector has opening $\pi-2\delta$, we can choose $1<\rho<\pi/(\pi-2\delta)$. Hence the Phragm\'en--Lindel\"of theorem \cite[Lecture~6, Theorem~1, p.~37]{Lev} extends the bound throughout the sector. Letting $\delta\downarrow0$ gives $|p(z)|\leq C_0(1+|z|)^\nu$ in the right half-plane. Applying the same argument to $p(-z)$ covers the left half-plane. Since \(\nu<1\), the entire function \(p\) has sublinear growth and hence is constant by the generalized Liouville theorem. 
\end{proof}

\begin{proof}[Proof of completeness in Theorem~\ref{main}]
For $G$ as above and arbitrary $X\in L^2(\R;\C^2)$, consider $p(z)=\langle R_{\D}(z)X,G\rangle$. At each eigenvalue $\lambda$, the vectors $N_\lambda^jP_\lambda X$ in \eqref{laurent} all lie in the generalized eigenspace at $\lambda$. Since $G$ is orthogonal to this space, pairing with $G$ removes every pole. Hence $p$ extends to an entire function.

By Cauchy--Schwarz,
\[
 |p(z)|\leq\|R_{\D}(z)\|\,\|X\|_2\|G\|_2
 \qquad(z\notin\sigma(\D)).
\]
Applying the upper bound in \eqref{res}, multiplying by $|\Xi(z)|$ and using $|\Xi(z)|\leq\Xi(iy)$ from \eqref{Fourier}, we obtain
\[
 |\Xi(z)p(z)|\leq C\|X\|_2\|G\|_2\big(|\Xi(z)|+\Xi(iy)\big)
 \leq 2C\|X\|_2\|G\|_2\Xi(iy).
\]
By continuity the estimate holds throughout the plane. Hence $p$ is constant by Lemma~\ref{growth} with $\nu=0$.

The resolvent identity $R_{\D}(z)-R_{\D}(0)=zR_{\D}(z)R_{\D}(0)$ gives
\[
 0=p'(0)=\langle R_{\D}(0)^2 X,G\rangle,
\]
noting that $0$ belongs to the resolvent set since $\Xi(0)>0$. The range of \(R_{\mathcal D}(0)\) is \(\operatorname{dom}\mathcal D\), which is dense since it contains \(C_c^\infty(\mathbb R;\mathbb C^2)\). Hence for each \(X\in L^2(\mathbb R;\mathbb C^2)\) we can choose \(X_n\) such that \(R_{\mathcal D}(0)X_n\to X\). By continuity,
\[
R_{\mathcal D}(0)^2X_n\longrightarrow R_{\mathcal D}(0)X.
\]
Thus \(R_{\mathcal D}(0)^2\) also has dense range. Since \(G\) is orthogonal to this range, we conclude that \(G=0\).\end{proof}

\section{Critical line zeros as reflectionless frequencies}\label{reflection}

At which frequencies does a wave sent in from the left produce no reflected wave? We shall see that the integrating factors from Section~\ref{ends} give the amplitudes of two traveling waves and that Riemann's $\Xi$ is the reflection coefficient.

\paragraph{The transfer matrix.}
Fix $z\in\C$. Before imposing square integrability, take any solution of $(A-z)u=0$ and $(B-z)v=-u$ and put
\[
 a=u/h_z,\qquad b=h_zv.
\]
As in the derivation of \eqref{primitive}, we obtain
\[
 a'=0,\qquad b'=ih_z u=iF(x)e^{2izx}a.
\]
Thus \(a\) is constant, and the rapid decay of \(F\) ensures that \(b\) has limiting values at both ends. Integration gives the transfer matrix
\begin{equation}\label{transfer}
 \begin{pmatrix}a(+\infty)\\ b(+\infty)\end{pmatrix}
 =\begin{pmatrix}1&0\\ i\Xi(z)&1\end{pmatrix}
 \begin{pmatrix}a(-\infty)\\ b(-\infty)\end{pmatrix}.
\end{equation}
For a Dirac eigenfunction normalized by $u=h_z$, we have $a=1$ and $b$ vanishes at both ends by Section~\ref{ends}, forcing $\Xi(z)=0$.\footnote{Lunyov and Malamud \cite[proof of Proposition~6.2]{LM} give a finite interval analogue of this construction in a study of completeness unrelated to the Riemann zeta function. By requiring the second component to vanish at both endpoints of $[0,1]$, they realize the zeros of $\int_0^1 t e^{-izt}\,dt$ as Dirac eigenvalues.}

\paragraph{Reflection.} Consider two waves $U$ and $V$ traveling in opposite directions at unit speed, governed by
\[
 \partial_t U+\partial_x U=0,\qquad
 \partial_t V-\partial_x V=F(x)U.
\]
The medium is active, since the rightward wave \(U\) drives the leftward wave \(V\) via the forcing term \(FU\) without itself being attenuated.

For angular frequency $z>0$ put
\[
 U(x,t)=a(x)e^{-iz(t-x)},\qquad
 V(x,t)=i b(x)e^{-iz(t+x)}.
\]
Substitution yields exactly the equations for $a$ and $b$ above, and so $a$ is constant. For a unit incident wave from the left and no incident wave from the right we have $a(-\infty)=1$ and $b(+\infty)=0$. By \(\eqref{transfer}\) the transmitted amplitude at \(+\infty\) is \(1\). Denoting the reflection coefficient by \(\mathcal R(z)\), we obtain
\[
\boxed{\mathcal R(z)\coloneqq ib(-\infty)=\Xi(z).}
\]
Thus \emph{the reflected wave vanishes at $-\infty$ if and only if $\tfrac12+iz$ is a zero of the Riemann zeta function.} Every part of the medium generates a leftward wave, yet at a zero of \(\Xi\) these waves interfere destructively and no reflected wave emerges from the medium as a whole.

At a positive real zero of order $m$ of $\Xi$, the reflected intensity $|\mathcal R(z)|^2$ vanishes to order $2m$.

\emph{Note.} Berry \cite[(2.3)]{Be} used the same kernel, scaled as $F(u/2)/2$, to predict dark directions in a radiation pattern. Yu, Piao and Park \cite[(5)]{YPP} related zeta zeros to reflectionless wavelengths in the first Born approximation. Here the absence of feedback makes the reflection formula exact.

\section{Zeta zeros as eigenvalues of a scalar first order operator (Theorem~\ref{scalarthm})}\label{scalar}

Do we really need a system of two differential equations to obtain the Riemann zeta zeros as eigenvalues? As we show in Theorem~\ref{scalarthm} below, a single first order differential equation suffices, at the cost of imposing one integral condition on the domain of the scalar operator. We thus recover the same spectrum as $\D$, with the same algebraic multiplicities.

Recall that the eigenvalue equation for $\D$ reads
\[
 (A-z)u=0,\qquad (B-z)v=-u.
\]
The first equation involves only $u$ and admits a nonzero solution $u=h_z$ in $\V$ for every $z\in\C$. The role of the second equation is to select the desired eigenvalues by imposing the condition
\[
 \int_\R u^2\,dx=0,
\]
as we saw in deriving \eqref{primitive}.

One might therefore hope to obtain the desired scalar operator simply by restricting the domain of $A$ to functions satisfying this integral condition. Unfortunately, the condition fails to define a linear subspace of $\V$. To see why, suppose $\Xi(z)=0$. Then $h_z$ and $h_{-z}$ both satisfy the condition, whereas their sum does not, since
\[
 \int_\R (h_z+h_{-z})^2\,dx=\Xi(z)+2\Xi(0)+\Xi(-z)=2\Xi(0)>0,
\]
using that $h_zh_{-z}=F$ and $\Xi(z)=\Xi(-z)=0$.

The way around this difficulty is to take
\[
 w=u^2
\]
as the new unknown. The integral condition becomes linear, and remarkably the differential equation \emph{remains} linear too. Indeed, since $u'=(iz-q)u$, we have
\[
 w'=2uu'=2(iz-q)w,
\]
or equivalently
\[
 -\frac i2 w'-iqw=zw.
\]
We are thus led to define the scalar operator
\begin{equation}\label{scalarop}
 \boxed{\displaystyle Tw=-\frac i2 w'-iqw},\qquad
 \operatorname{dom}T=\{w\in\V:\ell(w)=0\},\qquad
 \ell(w)\coloneqq\int_\R w(x)\,dx .
\end{equation}
Recall that the potential $q=-F'/(2F)$ is determined by Riemann's Fourier kernel $F$.

Does eliminating the coupling from $\D$ restore symmetry? The imaginary potential alone prevents symmetry of the scalar operator $T$, as we now see. Choose a nonzero real-valued $w\in C_c^\infty(\R)$ of integral zero supported where $q>0$. Then $w\in\operatorname{dom}T$ and integration by parts yields $\langle Tw,w\rangle=-i\int_\R q(x)w(x)^2\,dx$. This nonzero imaginary value is incompatible with symmetry, which would require \(\langle Tw,w\rangle=\langle w,Tw\rangle=\overline{\langle Tw,w\rangle}\).

\begin{figure}[p]
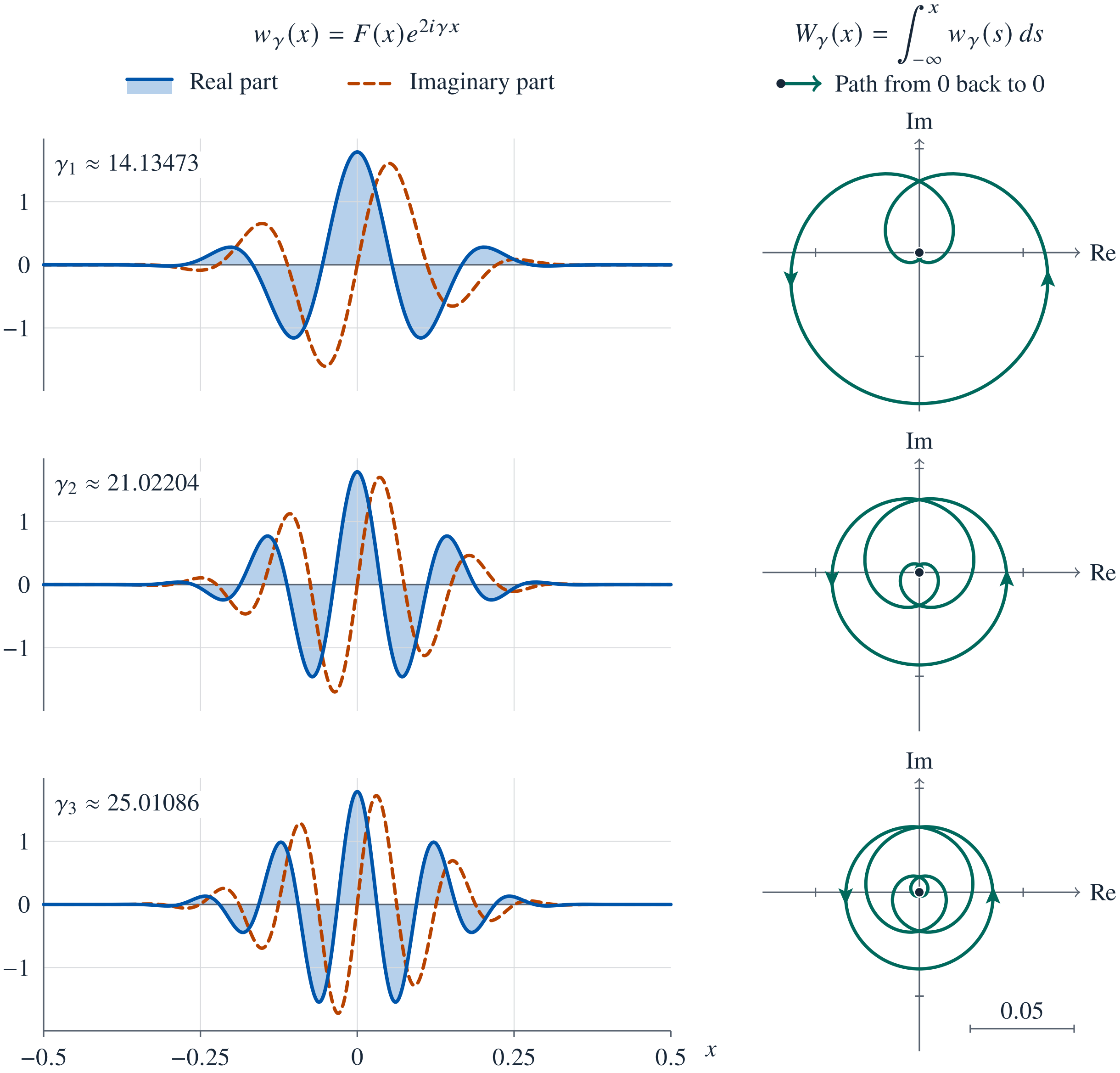

\capstart
\centering
\definecolor{ink}{RGB}{24,39,56}
\definecolor{realcurve}{RGB}{0,85,170}
\definecolor{imagcurve}{RGB}{183,66,0}
\definecolor{area}{RGB}{182,208,235}
\definecolor{trace}{RGB}{0,105,92}


\makeatletter
\long\def\@makecaption#1#2{%
  \vskip\abovecaptionskip
  \UseTaggingSocket{caption/begin}{\@current@float@struct}%
  \UseTaggingSocket{caption/label/begin}%
  \UseSocket{caption/label}{#1}%
  \UseTaggingSocket{caption/label/end}%
  \UseTaggingSocket{para/begin}%
  #2\par
  \UseTaggingSocket{caption/end}%
  \vskip\belowcaptionskip}
\makeatother
\caption[Scalar eigenfunctions at the first three positive eigenvalues]{\small
Scalar eigenfunctions at the first three positive eigenvalues.
\textit{What brings the green curve back to the origin?}
Imagine tracing it with a pen. As $x$ runs from $-\infty$ to $+\infty$, the tip moves with velocity $w_\gamma(x)$.
Its vertical velocity, the dashed curve on the left, is odd. Hence for every real $\gamma$ the pen returns to its starting height. Does it also return to its starting point? The answer lies in the shaded areas. Since $w_\gamma=u_\gamma^2$, squaring the first Dirac component turns a balance of norms into a balance of areas. The net horizontal displacement is
\[
 \Xi(\gamma)=\int_{\R}\re w_\gamma(x)\,dx
 =\|\re u_\gamma\|_2^2-\|\im u_\gamma\|_2^2 .
\]
The pen returns to the origin precisely when the areas above and below the axis balance over the whole real line.
\par\smallskip
The loops grow tighter as $\gamma$ gets larger, yet all three curves have \emph{exactly the same length}, because the pen moves at speed $|w_\gamma(x)|=F(x)$, so that in each case it travels a distance $\int_{\R} F(x)\,dx=\Xi(0)$.
\par\smallskip
The primitives were computed by Gauss--Legendre quadrature from the left, without requiring the curves to close up.}\label{scalarplots}
\end{figure}

Notice that for $u=h_z$ the new unknown is precisely the integrand in Riemann's Fourier formula \eqref{Fourier},
\[
 w_z(x)\coloneqq h_z(x)^2=F(x)e^{2izx},
\]
and hence $\ell(w_z)=\Xi(z)$. Figure~\ref{scalarplots} shows $w_\gamma$ and its primitive for the first three positive eigenvalues $\gamma$.

\begin{theorem}[A scalar first order operator with one integral condition]\label{scalarthm}
The operator $T$ is closed and densely defined in $L^2(\R;\C)$, has compact resolvent and commutes with $\PT$. Its spectrum consists exactly of the zeros of $\Xi$. If \(\lambda\) is a zero of order \(m\), then \(T\) has exactly one Jordan block at \(\lambda\), of size \(m\), with Jordan chain
\[
w_{\lambda,j}(x)\coloneqq\frac{1}{j!} (2ix)^j F(x)e^{2i\lambda x},
\qquad 0\leq j<m.
\]
As \(\lambda\) ranges over the zeros of \(\Xi\), these chains span a dense subspace of \(L^2(\mathbb R;\mathbb C)\). The operator \(T\) is not boundedly similar to a normal operator. 
\end{theorem}

\begin{proof}
\leavevmode\pdfbookmark[2]{Closedness, density of the domain and PT symmetry}{scalar-domain}%
\textbf{Closedness, density of the domain and $\PT$ symmetry.}\quad
Write \(\widetilde{T}\) for the operator given in \eqref{scalarop} but without the integral-zero condition. Since $2\widetilde{T}=-i(\partial_x+2q)$ is just the operator \(A\) from Section~\ref{ends} with \(q\) replaced by \(2q\), one finds that $\V$ is the maximal domain for $\widetilde{T}$ and that the graph norm is equivalent to $\|\cdot\|_{\V}$. We want to show that imposing the integral-zero condition preserves closedness of the operator. By \eqref{tails} and Cauchy--Schwarz,
\[
 \|w\|_1\leq\|(1+q^2)^{-1/2}\|_2 \, 
          \big(\|w\|_2^2+\|qw\|_2^2\big)^{\!1/2} .
\]
Hence $|\ell(w)|\leq\|w\|_1\leq C\|w\|_{\mathcal V}$, and so \(\ell\) is continuous in the graph norm of \(\widetilde T\). Consequently, \(\operatorname{dom}T=\ker\ell\) is a closed subspace of \(\mathcal V\) and is therefore complete in the graph norm. Thus \(T\) is closed. For density, fix $\varphi\in C_c^\infty(\R;\C)$ of integral one. For each $f\in C_c^\infty(\R;\C)$, the function $f(x)-\ell(f)R^{-1}\varphi(x/R)$ belongs to $\operatorname{dom}T$ and converges to $f$ in $L^2(\R;\C)$ as $R\to\infty$. Next, since \(\ell(\mathcal{PT}w)=\overline{\ell(w)}\), the integral-zero condition is preserved by \(\mathcal{PT}\). The reality and oddness of \(q\) ensure that \(\mathcal{PT}\) preserves \(\mathcal V\) and that \(T\mathcal{PT}w=\mathcal{PT}Tw\) for all \(w\in\operatorname{dom}T\). Thus $T$ commutes with $\PT$. 

\tagtool{sec-add-grouping=false}
\proofstep{How the integral condition selects the eigenvalues}%
Let \(z\in\mathbb C\). Since \(h_z\in\mathcal V\) is bounded, we find that \(w_z=h_z^2\) also belongs to \(\mathcal V\), which is the domain of \(\widetilde T\). The equation \((\widetilde T-z)w=0\) reads \(w'=2(iz-q)w\), or equivalently \((e^{2Q-2izx}w)'=0\). Thus the general solution is \(w=Ce^{-2Q(x)+2izx}=Cw_z\), and so every complex number is an eigenvalue of \(\widetilde T\). Since \(\ell(w_z)=\Xi(z)\) by \(\eqref{Fourier}\), the eigenvalues of \(T\) are precisely the zeros of \(\Xi\).

\proofstep{Construction and compactness of the resolvent}%
We first construct a right inverse \(V_z\) for \(\widetilde T-z\). Put \(y=\im z\) and take \(x_0=x_0(y)\) as in Section~\ref{ends}, so that \(q(x_0)=-y\). For \(f\in L^2(\R;\C)\) define
\[
 (V_z f)(x)=2i w_z(x)\int_{x_0}^x\frac{f(s)}{w_z(s)}\,ds .
\]
Since \(w_z=h_z^2\), squaring the kernel estimate for \(U_z\) from Section~\ref{ends} yields, for \(s\) between \(x_0\) and \(x\),
\[
\left|\frac{w_z(x)}{w_z(s)}\right|
=\left|\frac{h_z(x)}{h_z(s)}\right|^2
\leq e^{-|x-s|^2+2M|x-s|}.
\]
Since the majorant is integrable as a function of \(x-s\), Young's inequality yields \(\|V_z\|\leq C\) uniformly in \(z\). Now put \(w=V_zf\). Differentiation gives $(\widetilde T-z)w=f$ in the sense of distributions. Since \(w\) and \(\widetilde Tw=f+zw\) both belong to \(L^2(\mathbb R;\mathbb C)\), maximality of the domain of \(\widetilde T\) implies that \(w\in\mathcal V\). Further, the graph estimate yields
\[
\|w\|_{\mathcal V}
\leq C\big(\|w\|_2+\|f+zw\|_2\big)
\leq C_z\|f\|_2.
\]
Thus \(V_z:L^2(\mathbb R;\mathbb C)\to\mathcal V\) is a bounded right inverse for \(\widetilde T-z\), for each fixed \(z\). 

We now return to \(T\) by imposing the integral-zero condition. The general solution of \((\widetilde T-z)w=f\) is
\[
w=V_zf+aw_z,\qquad a\in\mathbb C.
\]
For \(w\) to belong to \(\operatorname{dom}T\) we require
\[
0=\ell(w)=\ell(V_zf)+a\Xi(z).
\]
If \(\Xi(z)\ne0\), this condition determines \(a\) uniquely, yielding
\[
(T-z)^{-1}f=w=V_zf-w_z\frac{\ell(V_zf)}{\Xi(z)}.
\]
The formula shows that $(T-z)^{-1}$ maps $L^2(\R;\C)$ boundedly into $\V$, since $V_z$ does, $\ell$ is continuous on $\V$ and $w_z\in\V$. The compact embedding $\V\hookrightarrow L^2(\R;\C)$ therefore implies that the resolvent is compact.

We have thus shown that every \(z\) for which \(\Xi(z)\ne0\) belongs to the resolvent set. Consequently, the spectrum of \(T\) consists exactly of the zeros of \(\Xi\).

\proofstep{Zero orders and Jordan chains}%
The superexponential decay of $F$ and the growth estimate \eqref{tails} for $q$ allow us to differentiate $w_z=F e^{2izx}$ in $\V$, as we now explain. For $|z|\le R$, the functions $w_z$, $\partial_x w_z$ and $qw_z$ and their first $z$ derivatives are bounded in modulus by $C_R(1+|x|)(1+|q|)F e^{2R|x|}$, which belongs to $L^2(\R;\C)$. Thus $z\mapsto w_z$ is entire in $\V$ by dominated convergence.

At a zero $\lambda$ of order $m$, the functions $w_{\lambda,j}$ in Theorem~\ref{scalarthm} are the first $m$ Taylor coefficients of $w_z$. Extending the notation to all $j\geq0$, we have
\[
 w_{\lambda,j}=\frac{1}{j!}\left.\frac{\partial^j w_z}{\partial z^j}\right|_{z=\lambda}.
\]
Differentiating $j$ times with respect to $z$ in the identities $\ell(w_z)=\Xi(z)$ and $(\widetilde T-z)w_z=0$, setting $z=\lambda$ and dividing by $j!$, we obtain
\[
 \ell(w_{\lambda,j})=\frac{\Xi^{(j)}(\lambda)}{j!}\qquad \text{and} \qquad 
 (\widetilde{T}-\lambda)w_{\lambda,j}=w_{\lambda,j-1}\quad(j\geq1).
\]
Since $\lambda$ is a zero of order $m$, the first identity shows that $w_{\lambda,0},\ldots,w_{\lambda,m-1}$ satisfy the integral-zero condition and hence belong to $\operatorname{dom}T$. We may therefore replace $\widetilde{T}$ by $T$ in the second identity for $1\leq j<m$. Since $w_{\lambda,0}=w_\lambda$ is an eigenfunction, these functions form a Jordan chain of length $m$. It cannot extend since every solution of $(\widetilde{T}-\lambda)w=w_{\lambda,m-1}$ equals $w_{\lambda,m}+Cw_{\lambda,0}$ and has integral $\Xi^{(m)}(\lambda)/m!\ne0$. Further, the eigenspace is one dimensional, and so the block is unique.

\proofstep{Completeness of the Jordan chains}%
How can a collection of functions, each of integral zero, span a dense subspace of $L^2(\R;\C)$? After all, integrating any of these functions against the constant function $1$ gives zero. The saving grace is that the constant function $1$ does not belong to $L^2(\R;\C)$. As we shall show, any function in $L^2(\R;\C)$ that is orthogonal to all the Jordan chains must be constant, and hence zero.

We follow the strategy used to prove completeness in Theorem~\ref{main}, with the simplification that the explicit formulas for the Jordan chains enable us to dispense with the resolvent. Suppose $G\in L^2(\R;\C)$ is orthogonal to all the Jordan chains. We apply Lemma~\ref{growth} to the function
\[
 p(z)=\frac{\langle w_z,G\rangle}{\Xi(z)}.
\]
At each zero $\lambda$ of $\Xi$ of order $m$, the first $m$ Taylor coefficients of the numerator, $\langle w_{\lambda,j},G\rangle$ for $0\leq j<m$, vanish by orthogonality. Thus $p$ extends to an entire function. To check the growth hypothesis, use $|h_z|=h_{iy}$ and the graph estimate \eqref{graph} applied to $Ah_{iy}=iyh_{iy}$ to obtain
\[
 \|h_{iy}\|_\infty^2\leq 2\|h_{iy}\|_2\|h_{iy}'\|_2
 \leq C(1+|y|)\Xi(iy),\qquad
 \|w_z\|_2\leq\|h_{iy}\|_\infty\|h_{iy}\|_2
 \leq C(1+|y|)^{1/2}\Xi(iy).
\]
Hence $|\Xi(z)p(z)|\leq C_G(1+|y|)^{1/2}\Xi(iy)$ and so $p(z)\equiv a$ by Lemma~\ref{growth} with $\nu=1/2$. By \eqref{Fourier}, the identity $\langle w_z,G\rangle=a\Xi(z)$ for all real $z$ means that the Fourier transform of the integrable function $F(\overline G-a)$ vanishes identically. Fourier uniqueness and positivity of $F$ imply that $G$ is constant almost everywhere. Hence $G=0$, since the only square integrable constant on the real line is zero.

\proofstep{Not similar to normal}%
As we saw in Section~\ref{complete}, bounded similarity to a normal operator would imply that the resolvent remains uniformly bounded whenever $z$ stays a fixed positive distance from the spectrum. We shall contradict this conclusion on the line $z=r+i$, which stays at least $1/2$ from the spectrum since $\sigma(T)$ lies in the strip $|\im z|<1/2$.

How can we construct approximate eigenfunctions so far from the spectrum? Recall that $w_z$ satisfies the differential equation $(\widetilde{T}-z)w_z=0$ exactly, and fails to be an eigenfunction of $T$ only because $\ell(w_z)=\Xi(z)\ne0$. Yet this integral tends exponentially to zero as $r\to\infty$, by \eqref{decay} with $j=0$ and $y=1$. We can therefore satisfy the integral-zero condition by a small correction. 

With $\varphi$ of integral $1$ as chosen at the beginning of the proof, put $f_r=w_z-\Xi(z)\varphi$. 
Then $\ell(f_r)=0$ and hence $f_r\in\operatorname{dom}T$. Since \(w_i=|w_z|\), the reverse triangle inequality yields
\[
\big|\|f_r\|_2-\|w_i\|_2\big|
\leq|\Xi(z)|\,\|\varphi\|_2\longrightarrow0,
\]
and hence \(\|f_r\|_2\to\|w_i\|_2>0\) as $r \to \infty$. On the other hand,
\[
 \|(T-z)f_r\|_2=|\Xi(z)|\,\|(\widetilde{T}-z)\varphi\|_2\longrightarrow0,
\]
since the second factor grows at most linearly in $r$. Consequently,
\[
 \|(T-z)^{-1}\|\geq\frac{\|f_r\|_2}{\|(T-z)f_r\|_2}\longrightarrow\infty,
\]
giving the desired contradiction.
\end{proof}

\subsection*{Earlier scalar problems}\pdfbookmark[2]{Earlier scalar problems}{earlier}

\paragraph{Same eigenvalues, different spectra.}
In logarithmic coordinates \(t=e^x\), Yakaboylu’s potential remains bounded at the left end, since \(\mu(e^x)\to-1\) as \(x\to-\infty\) \cite[(21)--(23)]{Y}. In our problem the potential grows in modulus at both ends, enabling us to establish compactness of the resolvent and hence to rule out any spectrum other than eigenvalues.

As in our scalar problem, a single integral condition in Yakaboylu's first order problem \cite[Theorem~3.3, (39)--(42)]{Y} selects the zeros of \(\Xi\) as eigenvalues. Yet his residual spectrum contains the half-plane $\im z<-1$ in his sign convention \cite[Remark~3.6]{Y}. Thus even under RH Yakaboylu’s spectrum contains nonreal points. For our operator \(T\), however, reality of the full spectrum is equivalent to RH by Theorem~\ref{scalarthm}.

\paragraph{How does one integral condition account for decay at both ends?}
We reduce Hedenmalm's second order equation to ours by differentiating a rescaled solution, as we now show. His equation \cite[Section~3.2, Theorem~3.3.3]{H} on $t>0$ is $\mathbf L_{\phi_{00}}(\mathbf D^\times+z)u_z^{\mathrm H}=0$, where we use the superscript $\mathrm H$ for Hedenmalm and
\ifdefined\pdfinterwordspaceoff\pdfinterwordspaceoff\fi
\[
 \mathbf D^\times=-it\partial_t,\qquad
 \mathbf L_\phi f=\mathbf D^\times f+f\mathbf D^\times\phi,\qquad
 \phi_{00}(t)=-\log\Theta_{00}(it^2).
\]
\ifdefined\pdfinterwordspaceon\pdfinterwordspaceon\fi
Put $t=e^{2x}$. Then $\mathbf D^\times=-\tfrac i2\partial_x$ and $\Theta_{00}(it^2)=F(x)/4$ by \cite[(1.2.3)]{H} and \eqref{kernel}. Thus $\mathbf D^\times\phi_{00}=-iq$ and $\mathbf L_{\phi_{00}}=\widetilde T$ as differential expressions.

Set $W_z(x)=2t^{iz}u_z^{\mathrm H}(t)$. Differentiating $u_z^{\mathrm H}(t)=\tfrac12 t^{-iz}W_z(x)$ yields
\[
 \mathbf L_{\phi_{00}}(\mathbf D^\times+z)u_z^{\mathrm H}
 =-\tfrac i4 t^{-iz}(\widetilde T-z)W_z',
\]
and so $W_z'$ satisfies our scalar equation $(\widetilde T-z)W_z'=0$. Why the factor $2$ in $W_z$? With Hedenmalm's normalization \cite[Theorem~3.3.3]{H} we have
\[
 W_z(x)=2\int_0^t s^{iz}\Theta_{00}(is^2)\,\frac{ds}{s}.
\]
Since $dt/t=2\,dx$, we obtain $W_z'(x)=4t^{iz}\Theta_{00}(it^2)=F(x)e^{2izx}=w_z(x)$.

Now let us examine the two boundary conditions in Table~\ref{comparison}. Decay at $t=0$ fixes the constant of integration by requiring $W_z(-\infty)=0$. Thus $W_z(x)=\int_{-\infty}^x w_z(s)\,ds$. Decay at $t=\infty$ now requires
\[
 0=W_z(+\infty)=\ell(w_z)=\Xi(z).
\]
Conversely, if $\ell(w_z)=0$, then $W_z(x)=-\int_x^\infty w_z(s)\,ds$. Since $w_z$ decays faster than every exponential and $|t^{iz}|=t^{-\im z}$, the two integral representations yield the required decay of $u_z^{\mathrm H}$ at both ends. Thus taking $w=W_z'$ converts Hedenmalm's generalized eigenvalue problem into the ordinary eigenvalue problem $Tw=zw$, with his two boundary conditions accounting precisely for the single integral condition in the domain of $T$. Although the transformation from \(u_z^{\mathrm H}\) to \(w\) depends explicitly on the spectral parameter \(z\), the resulting operator \(T\) and its domain are independent of \(z\). 

Finally, where does Hedenmalm's solution appear in our Dirac system? At a zero of $\Xi$, normalizing by $u=h_z$, we find from \eqref{primitive} that
\[
 W_z'=u^2,\qquad W_z=-iuv.
\]
In particular, \(h_{-z}(x)v(x)=2i u_z^{\mathrm H}(t)\). Here again the transformation from \(u_z^{\mathrm H}\) to \(v\) depends explicitly on the spectral parameter \(z\), although the Dirac operator \(\D\) and its domain are independent of \(z\).

\subsection*{Use of generative AI}\pdfbookmark[1]{Use of generative AI}{ai-use}
OpenAI Codex (GPT~6.3~Astra) was used in the research and writing. I posed the problem, suggested seeking a $\PT$-symmetric Dirac operator with analytic coefficients, and proposed testing candidate operators against the asymptotic zero count. I also asked whether the first equation of the system could lead to a scalar formulation.

Codex proposed choosing the first component $u$ of a Dirac eigenfunction so that $u^2$ is the integrand in Riemann's Fourier formula \eqref{Fourier}. It constructed both operators, developed the proofs, searched the literature and drafted the manuscript. I revised the exposition in detail and guided the comparisons with work of earlier authors. I have checked all the proofs and take full responsibility for the contents of this paper.

\subsection*{Acknowledgments}
This research was encouraged by conversations with Romain Speciel during the special session on Spectral Geometry at the Canadian Mathematical Society's Winter Meeting in December 2026. 
My research was supported by grants from the Simons Foundation (\#964018) and the National Science Foundation (\#2246537). This work was supported in part by a grant of access to OpenAI models through the ChatGPT for Academic Researchers program.

\bigskip
\noindent\begin{minipage}{\linewidth}
\small
\textbf{Richard S.\ Laugesen}\par
Department of Mathematics\par
University of Illinois Urbana--Champaign\par
Urbana IL 61801, USA\par
\href{mailto:Laugesen@illinois.edu}{\texttt{Laugesen@illinois.edu}}\qquad
\href{https://orcid.org/0000-0003-1106-7203}{ORCID 0000-0003-1106-7203}\par
\medskip
\footnotesize
\textbf{License.} To the extent of the rights held by the depositor, this manuscript and its \TeX{} source are licensed under \href{https://creativecommons.org/licenses/by/4.0/}{Creative Commons Attribution 4.0 International (CC BY 4.0)}.\par
\end{minipage}
\end{document}